\documentclass[12pt,a4paper]{article}
\usepackage[T1]{fontenc}
\usepackage{lmodern}
\usepackage[a4paper,left=27mm,right=27mm,top=27mm,bottom=27mm,
 headheight=16pt,headsep=13pt,footskip=32pt]{geometry}
\usepackage{amsmath,amssymb,mathtools,amsthm,microtype}
\usepackage{tikz}
\usetikzlibrary{arrows.meta}
\usepackage{fancyhdr}
\usepackage[unicode,colorlinks,hypertexnames=false]{hyperref}
\usepackage{bookmark}
\definecolor{ink}{HTML}{000000}
\definecolor{ocean}{HTML}{115C70}
\definecolor{muted}{HTML}{46606F}
\definecolor{pale}{HTML}{AECCD1}
\definecolor{wash}{HTML}{EAF4F4}
\definecolor{rust}{HTML}{9C481E}
\hypersetup{linkcolor=ocean,citecolor=ocean,urlcolor=ocean,
 pdftitle={On the norm of the vector Riesz transform},
 pdfauthor={Komla Domelevo and Stefanie Petermichl},
 pdfsubject={The vector Riesz transform and the Hilbert transform on real scalar inputs},
 pdfkeywords={Riesz transforms, Bellman functions, sharp constants, Fourier multipliers},
 pdfdisplaydoctitle=true,bookmarksopen=true,bookmarksdepth=2}
\newcommand{\running}[1]{\markboth{#1}{#1}}
\newcommand{\folio}{\sffamily\small\bfseries\color{ocean}\thepage}
\fancypagestyle{first}{\fancyhead{}}
\makeatletter
\renewcommand{\section}{\@startsection{section}{1}{0pt}
 {-2.6ex plus -1ex minus -.2ex}{1.25ex plus .2ex}
 {\normalfont\Large\bfseries\color{ink}}}
\renewcommand{\subsection}{\@startsection{subsection}{2}{0pt}
 {-2ex plus -.7ex minus -.1ex}{.85ex plus .2ex}
 {\normalfont\large\bfseries\color{ocean}}}
\makeatother
\newtheoremstyle{paper}{7pt}{7pt}{\itshape}{}{\bfseries\color{ocean}}{.}{.45em}{}
\theoremstyle{paper}
\newtheorem{theorem}{Theorem}
\newtheorem{proposition}[theorem]{Proposition}
\newtheorem{lemma}[theorem]{Lemma}
\newtheorem{corollary}[theorem]{Corollary}
\newcommand{\lead}[1]{\par\addvspace{5pt}\noindent{\bfseries\color{ocean}#1.}\enspace}
\newcommand{\R}{\mathbb R}
\newcommand{\C}{\mathbb C}
\newcommand{\T}{\mathbb T}
\newcommand{\D}{\mathbb D}
\newcommand{\Z}{\mathbb Z}
\newcommand{\A}{\mathcal A}
\newcommand{\E}{\mathcal E}
\newcommand{\eps}{\varepsilon}
\newcommand{\av}[1]{\bigl\langle #1\bigr\rangle}
\newcommand{\re}{\operatorname{Re}}
\newcommand{\im}{\operatorname{Im}}

\newcommand{\cmark}[1]{\tag{\textcolor{ocean}{\textbf{#1}}}}
\newcommand{\sect}[1]{\S\hspace{.05em}\ref{#1}}

\begin{document}
\color{ink}\pagecolor{white}
\setlength{\abovedisplayskip}{10pt plus 2pt minus 2pt}
\setlength{\belowdisplayskip}{10pt plus 2pt minus 2pt}
\setlength{\abovedisplayshortskip}{5pt}
\setlength{\belowdisplayshortskip}{7pt}
\thispagestyle{first}
\begin{center}
{\fontsize{23}{28}\selectfont\bfseries On the norm of the\\[2pt]
vector Riesz transform \par}
\vspace{10pt}
{\large Komla Domelevo and Stefanie Petermichl\par}
\end{center}
\vspace{3pt}
\begin{quotation}\small
\noindent\textbf{Abstract.}
For every \(n\ge2\) and \(1<p<\infty\), \(p\ne2\), we show that the
\(L^p\) norm of the vector Riesz transform on \(\R^n\) strictly exceeds
\(\cot(\pi/(2p^\ast))\), where \(p^\ast=\max\{p,p/(p-1)\}\).
\end{quotation}

\section{The question}\label{intro}
\running{The question}
Write \(R=\nabla(-\Delta)^{-1/2}=(R_1,\ldots,R_n)\) for the vector of Riesz transforms. We take real
scalar input functions and use Euclidean length $|\cdot|$ in the range. Let
\[
  N_{p,n}=\sup_{0\ne u\in L^p(\R^n;\R)}
       \frac{\big\|\,|Ru|\,\big\|_{L^p(\R^n)}}{\|u\|_{L^p(\R^n)}},
  \qquad |Ru|=\Big(\sum_{j=1}^n |R_ju|^2\Big)^{1/2}.
\]
Each component of the vector of Riesz transforms has the norm \(\cot(\pi/(2p^\ast))\), inherited from the Hilbert
transform on the line \cite{BW,IM,P}. Since \(|R_1u|\le |Ru|\), this is a
lower bound for \(N_{p,n}\). Can the other components increase the norm
strictly?

Ba\~nuelos formulates the best constant problem in
\cite[Problem 6, (3.4.14)]{B} and conjectures equality with the
one-dimensional constant. He later showed that for each fixed \(n\),
\(N_{p,n}/\cot(\pi/(2p))\to1\) as \(p\to\infty\)
\cite[Theorem~5.9]{BC}.

We begin with \(p=3/2\).
\begin{theorem}\label{main}
For every integer \(n\ge2\),
\[
                         N_{3/2,n}>\sqrt3 .
\]
\end{theorem}
The proof is indirect. We first ask what freedom remains
in a Bellman function if the norm of the whole vector
equals the norm of one component. The underlying idea
can be summarized quite simply.

\begin{center}
\emph{One dimension forces the formula.
Two dimensions break it.}
\end{center}

Indeed, functions depending on a single coordinate
determine the Bellman function on an open cone.
A perturbation involving two independent spatial
directions then contradicts the very inequality
that led to this formula.

We state the necessary inequality in \sect{shift}, show how it fails
in \sect{test} and prove its necessity in \S\S\ref{transfer}--\ref{conclude}.
Section~\ref{extension} treats all \(1<p<2\).
In \S\S\ref{othercone}--\ref{quarticsign} we take up \(p=4\).
The changes for general \(p>2\) are given in \sect{largerp}.
The sharp norm remains undetermined.

\section{The shifted inequality}\label{shift}
\running{The shifted inequality}
Fix \(n\ge2\). Throughout the proof of Theorem~\ref{main} we write
\[
 p=\frac32,\qquad h=\frac{\pi}{2p}=\frac{\pi}{3},
 \qquad K=\tan h=\sqrt3 .
\]
We retain the letters because the two identities \(K=\tan h\) and
\(ph=\pi/2\) will play different roles. Our hypothesis for contradiction
is that every real scalar \(u\in L^p(\R^n)\) satisfies
\begin{equation}
 \big\|\,|Ru|\,\big\|_{L^p(\R^n)}\le K\|u\|_{L^p(\R^n)} .
 \cmark{H}\label{H}
\end{equation}
Our Fourier multiplier is \(m(\xi)=i\xi/|\xi|\) for \(\xi\ne0\). We will transfer to the torus. 
On \(\T^2=(\R/2\pi\Z)^2\) we use the same letter \(R\) for the
two-component multiplier \(m(k)\), with \(m(0)=0\). Write \(\A\) for
the real, mean-zero trigonometric polynomials on \(\T^2\), and use
normalized averages. In particular,
\[
 \av{a}=\frac{1}{(2\pi)^2}\int_0^{2\pi}\!\int_0^{2\pi}
                    a(x,y)\,dx\,dy .
\]
A subscript specifies which variables we average when others are present. For functions of one variable, the same brackets denote
the normalized average over \(\T\). A subscript, when
present, indicates the variable or variables over which
we average.

\begin{proposition}\label{necessary}
Assume \eqref{H}. If \(g\in\A\) satisfies \(1+g>0\) and
\(|Rg|<K(1+g)\) at every point, then
\begin{equation}
        \av{\re\!\left[(1+g+i|Rg|)^p\right]}\ \ge\ 1 .
        \cmark{S}\label{S}
\end{equation}
\end{proposition}
We always use the principal power in the open right half-plane.
The two pointwise requirements say exactly that the pair
\((1+g,Rg)\) lies in the cone
\[
          \mathcal C_K=\{(s,v)\in\R\times\R^2:s>0,\ |v|<Ks\}.
\]
Thus \(s+i|v|\) makes an angle less than \(h\) with the positive real axis.

\lead{Where the \(1\) comes from}
We shall associate to each constant pair \((s,v)\) a Bellman function
\(B(s,v)\) by allowing perturbations \((u,Ru)\). Its value at the
origin records the norm inequality. Its value at \((1,0)\) will let us
compare that point with \((1+g,Rg)\). The shift in \eqref{S} is the
scalar coordinate of this second base point.

\lead{A check in one dimension}
If \(g\) depends only on \(x_1\), write \(Rg=(Tg,0)\).
Then \(1+g-iTg\) has only nonnegative frequencies, since
\(T\) has multiplier \(i\,\mathrm{sgn}(k_1)\). It is the boundary
value of an analytic polynomial with constant term \(1\). Its real
part is strictly positive on the boundary and hence on the closed
disc by the minimum principle. Its \(p\)-th power therefore has mean
\(1\). Taking real parts allows us to replace \(-Tg\) by \(|Tg|\)
pointwise. Thus \eqref{S} is an equality for these functions.

\newpage
\section{The three-frequency test}\label{test}
\running{The three-frequency test}
\subsection{Which moment can see two directions?}
For a real polynomial \(f\in\A\), put \(g=\eps f\). The pair
\((1+\eps f,\eps Rf)\) is uniformly close to \((1,0)\) for small
\(|\eps|\), so both signs of \(\eps\) are available. Introduce the
complex-valued function
\[
                        W=f+i|Rf|.
\]
This combines the two real quantities in \eqref{S} so that we can use
the ordinary binomial series. We first check the sign. In \eqref{S} we have \(|Rg|=|\eps|\,|Rf|\).
If \(\eps<0\), the number in that display is \(\overline{1+\eps W}\).
Conjugation commutes with the principal power here and leaves its real
part unchanged. Hence for either sign the expression in \eqref{S} is
\[
                    I(\eps)=\av{\re[(1+\eps W)^p]} .
\]
Since \(W\) is bounded, its binomial expansion converges uniformly for
\(|\eps|\|W\|_\infty<1\). The first two terms after the constant vanish
for \emph{every} such \(f\). Indeed,
\[
 \av{\re W}=\av f=0,\qquad
 \av{\re(W^2)}=\av{f^2}-\av{|Rf|^2}=0 .
\]
The second average vanishes by Plancherel, since \(\sum_j |m_j(k)|^2=1\)
for \(k\ne0\) and \(\widehat f(0)=0\). Thus
\begin{equation}
 I(\eps)=1+\binom{p}{3}\eps^3
              \av{f^3-3f|Rf|^2}+O_f(\eps^4).
 \label{expansion}
\end{equation}
If \eqref{S} holds for both signs of \(\eps\), the cubic coefficient
must vanish. This observation tells us what to look for.

\subsection{Choosing the frequencies}
We now seek a particularly simple choice of \(f\) for which
\[
  \av{f^3-3f|Rf|^2}\ne 0.
\]

Let us first consider which frequencies could contribute to
the two averages
\[
  \av{f^3}
  \qquad\text{and}\qquad
  \av{f|Rf|^2}
  =\sum_{j=1}^2\av{f(R_jf)^2}.
\]
Since the Riesz transforms are Fourier multipliers, the Fourier
support of each \(R_jf\) is contained in that of \(f\).
Expanding either expression into characters, we see that a
contribution to the average is possible only if three frequencies
from the Fourier support of \(f\) sum to zero.

We would like to achieve this with as few frequencies as possible,
while involving two independent spatial directions.
A natural choice is therefore to take three frequencies satisfying
the relation $k_1+k_2=k_3$.

\par\smallskip\noindent
\begin{minipage}[c]{.35\linewidth}
\centering
\begin{tikzpicture}[scale=1.02,>=Stealth,font=\small]
 \draw[thin,pale] (-.22,0)--(2.28,0) (0,-.22)--(0,2.1);
 \draw[very thick,ocean,->] (0,0)--(1.7,0)
 node[midway,below] {\(k_1\)};
 \draw[very thick,ocean,->] (0,0)--(0,1.7)
 node[midway,left] {\(k_2\)};
 \draw[dashed,muted,->] (1.7,0)--(1.7,1.7)
 node[midway,right] {\(k_2\)};
 \draw[very thick,rust,->] (0,0)--(1.7,1.7)
 node[above] {\(k_3\)};
 \fill[ink] (0,0) circle (1.4pt);
\end{tikzpicture}
\end{minipage}\hfill
\begin{minipage}[c]{.63\linewidth}
Take \(k_1=(1,0)\), \(k_2=(0,1)\), \(k_3=(1,1)\)
and put
\[
  f(x,y)=\cos x+\cos y+\cos(x+y).
\]
Thus $\operatorname{supp}\widehat f
  =\{\pm k_1,\pm k_2,\pm k_3\}$.
\end{minipage}

\medskip
If two frequencies are chosen from the same pair
\(\{\pm k_j\}\), their sum is either \(0\) or \(\pm2k_j\).
Neither can be cancelled by a frequency in the Fourier support
of \(f\). Consequently, only products involving all three
indices can contribute to the two averages above.

\subsection{The two cubic averages}\label{moments}
\running{The cubic calculation}
Use the abbreviations \(c_1=\cos x,\ c_2=\cos y,\ c_3=\cos(x+y)\)
and \(s_1,s_2,s_3\) for the corresponding sines. 
For every \((a,b)\in\Z^2\setminus\{(0,0)\}\), our choice
of Fourier multiplier gives
\[
 R\big(\cos(ax+by)\big)
 =-\frac{(a,b)}{\sqrt{a^2+b^2}}\sin(ax+by).
\]
In particular,
\[
       f= c_1+c_2+c_3 \qquad Rf=\left(-s_1-\frac{s_3}{\sqrt2},
                 -s_2-\frac{s_3}{\sqrt2}\right).
\]
\lead{Computing the cubic terms in $I(\eps)$}
By the observation in the preceding subsection, only products
involving all three indices contribute to the averages.
Since the three factors can occur in six different orders,
\[
  \av{f^3}=6\av{c_1c_2c_3}.
\]
Using the product formula for the first two cosines, we obtain
\begin{align*}
 \av{\cos x\cos y\cos(x+y)}
  &=\tfrac12\av{\cos^2(x+y)}
    +\tfrac12\av{\cos(x-y)\cos(x+y)}=\tfrac14.
\end{align*}
The second average is zero since the frequencies \((1,-1)\)
and \((1,1)\) differ even up to sign. It follows that
\[
  \av{f^3}=\tfrac32.
\]

Squaring the two components and adding yields
\[
           |Rf|^2=s_1^2+s_2^2+s_3^2+\sqrt2(s_1s_3+s_2s_3).
\]
After multiplication by \(f\), the squares have zero average. Of the
remaining products, only \(c_2s_1s_3\) and \(c_1s_2s_3\) contribute.
For the first we get
\begin{align*}
 \av{\cos y\sin x\sin(x+y)}
  &=\tfrac12\av{\cos^2 y}
    -\tfrac12\av{\cos y\cos(2x+y)}=\tfrac14 .
\end{align*}
Interchanging \(x,y\) gives the second. Hence
\[
 \av{f^3}=\tfrac32,
 \qquad
 \av{f|Rf|^2}=\sqrt2(\tfrac14+\tfrac14)=\frac{1}{\sqrt2},
 \qquad
 \av{\re(W^3)}=\frac32(1-\sqrt2).
\]
Since the generalized binomial coefficient \(\binom{3/2}{3}=-1/16\), equation~\eqref{expansion} reads
\begin{equation}
       I(\eps)=1+\frac{3}{32}(\sqrt2-1)\eps^3+O(\eps^4).
       \label{sign}
\end{equation}
This disproves \eqref{S}. Thus \(I(\varepsilon)<1\) for all sufficiently small
negative \(\varepsilon\), contradicting \eqref{S}.

\section{From the norm bound to a Bellman function}\label{transfer}
\running{Transference to the torus}
It remains to prove Proposition~\ref{necessary}. In this section and the next we work with arbitrary
\(1<p<\infty\) and assume that \eqref{H} holds for some
\(K>0\). We shall only need the particular choice of \(K\)
when identifying the Bellman function on a cone.

\subsection{Transference to two periodic variables}
We use two variables for the three frequencies of \sect{test}.
Periodicity will also let us place several perturbations on very
different scales while working on a probability space. We spell out the transfer because
the Euclidean norm in the range originally has \(n\) components
and only two remain in the limit.

\begin{lemma}\label{periodic}
If \eqref{H} holds on \(\R^n\) with \(n\ge2\), then
\(\av{|Ru|^p}\le K^p\av{|u|^p}\) for all \(u\in\A\) on \(\T^2\).
\end{lemma}
\begin{proof}
Write \(u(t)=\sum_{k\ne0} u_k e^{ik\cdot t}\), a finite sum. Embed
\(k\in\Z^2\) as \(\widetilde k=(k_1,k_2,0,\ldots,0)\) in \(\R^n\).
Choose a nonzero real Schwartz function \(\chi\) on \(\R^n\) whose
Fourier transform is compactly supported. Test \eqref{H} on
\[
                U_N(x)=\chi(x)u(Nx_1,Nx_2).
\]
For a single mode, undo the modulation after applying \(R\).
With the convention \(\widehat\chi(\xi)=\int\chi(x)e^{-ix\cdot\xi}\,dx\),
the resulting Fourier transform is
\[
  m(N\widetilde k+\eta)\widehat\chi(\eta)
       =m(\widetilde k+\eta/N)\widehat\chi(\eta).
\]
Since \(k\ne0\), the arguments of \(m\) on the right stay away from
zero for all large \(N\) on the fixed support of \(\widehat\chi\).
The product converges there in every derivative to
\(m(\widetilde k)\widehat\chi(\eta)\). Fourier inversion gives convergence
in the Schwartz class before we restore the modulation. Modulation
preserves the \(L^p\) norm. Summing the finitely many errors yields
\[
       RU_N(x)=\chi(x)(Ru)(Nx_1,Nx_2)+o_{L^p}(1),
\]
where the two-component output is padded with \(n-2\) zeros.

For every continuous \(a\) on \(\T^2\),
\[
 \int_{\R^n}|\chi(x)|^p a(Nx_1,Nx_2)\,dx
       \longrightarrow \|\chi\|_p^p\av a .
\]
For characters this is the Riemann--Lebesgue lemma, and uniform
approximation gives the general statement. Use it with \(a=|u|^p\)
and \(a=|Ru|^p\) in \eqref{H} raised to the \(p\)-th power. Cancelling
\(\|\chi\|_p^p>0\) proves the claim.
\end{proof}

\subsection{The Bellman function and its basic properties}\label{envelope}
\running{The Bellman function}
If \eqref{H} holds, then Lemma~\ref{periodic} gives
\[
  \av{|Ru|^p-K^p|u|^p}\le 0
  \qquad\text{for every } u\in\A.
\]
Since the zero polynomial belongs to \(\A\), the supremum
of these averages over \(\A\) is precisely zero.
We now ask how this supremum changes when we shift the
pair \((u,Ru)\) by a constant pair \((s,v)\). To this end, put
\begin{equation}
 \begin{split}
  P(s,v)&=|v|^p-K^p|s|^p,\\
  B(s,v)&=\sup_{u\in\A}\av{P(s+u,v+Ru)},
       \qquad (s,v)\in\R\times\R^2.
 \end{split}
 \label{defB}
\end{equation}

The scalar \(s\) and the vector \(v\) can be chosen
independently of one another. The Riesz transform acts
only on the perturbation \(u\). We emphasize that \(R\) here is the Riesz transform itself.
High-frequency modulation will allow us to recover the
familiar Bellman dynamics.

Choosing $u=0$ gives \(B\ge P\). We shall refer to \(P\) as the obstacle for \(B\). Lemma~\ref{periodic} gives
\(B(0,0)=0\). It is here that our hypothesis \eqref{H} enters the
construction. For \(r>0\), substituting \(u=rw\) in the supremum yields
\[
                        B(rs,rv)=r^p B(s,v).
\]
For each fixed \(u\) the average is continuous in \((s,v)\).
Thus \(B\) is lower semicontinuous, in particular measurable.
We allow \(+\infty\) as a value. The lower bound by \(P\) will
control the negative part in every limiting argument.

\subsection{Why only the length of the vector matters}
A general rotation of the plane need not preserve the frequency
lattice. We first use rotations with rational entries. Let \(Q\)
be one, and choose a positive integer \(d\) such that \(A=dQ^t\) has
integer entries. The map \(x\mapsto Ax\) on \(\T^2\) preserves
normalized Haar measure. Indeed, the average of every nonconstant
character remains zero since \(A^tk\ne0\) for \(k\ne0\).
For \(u_A(x)=u(Ax)\) we have
\[
        Ru_A(x)=Q(Ru)(Ax),
        \qquad m(A^tk)=m(dQk)=Qm(k).
\]
Thus \(u_A\in\A\) and
\[
 B(s,Qv)\ge\av{P(s+u_A,Qv+Ru_A)}
             =\av{P(s+u,v+Ru)}.
\]
Taking the supremum over \(u\) gives \(B(s,Qv)\ge B(s,v)\).
The inverse rotation gives equality.

To extend this identity to arbitrary rotations, we use
the density of rotations with rational entries in \(SO(2)\).
Indeed, by the tangent half-angle formulas, the points
\[
  \left(\frac{1-t^2}{1+t^2},\frac{2t}{1+t^2}\right),
  \qquad t\in\mathbb Q,
\]
have rational coordinates and are dense on the unit circle.

For a sequence of rational rotations \(Q_j\to Q\), lower semicontinuity gives
\(B(s,Qv)\le\liminf_j B(s,Q_jv)=B(s,v)\). Apply the same inequality
to \(Q^{-1}\) at \(Qv\). We conclude that
\begin{equation}
             B(s,v)=B(s,|v|e_1),\qquad e_1=(1,0).
             \label{rot}
\end{equation}

\section{Localization of the Bellman function}\label{loc}
\running{Localization}
\begin{lemma}\label{loclemma}
For every constant pair \((s,v)\) and every \(f\in\A\),
\begin{equation}
           B(s,v)\ \ge\ \av{B(s+f,v+Rf)} .
           \cmark{L}\label{L}
\end{equation}
\end{lemma}
From the definition alone we have this inequality with \(P\) in place
of \(B\) on the right. To see the extra assertion, put
\[
 X(x)=(s+f(x),v+Rf(x)),\qquad
 A_u(x)=\av{P\big(X(x)+(u(y),Ru(y))\big)}_y.
\]
Here \(x\) and \(y\) each run over a copy of \(\T^2\).
To understand the right-hand side of \eqref{L},
let us fix \(x\) and apply the definition of the
Bellman function at \(X(x)\). This gives
\[
  B(X(x))
  =\sup_{u\in\A}
  \av{P\big(X(x)+(u(y),Ru(y))\big)}_y
  =\sup_{u\in\A} A_u(x).
\]
Thus the inequality \eqref{L} we wish to prove reads
\[
  B(s,v)\ge
  \av{\sup_{u\in\A} A_u(x)}_x.
\]
The important point is that the supremum is taken
before averaging in \(x\). In particular, we are free
to choose a different test function \(u\) for each \(x\).
Choosing the same \(u\) for all \(x\) would give only
\[
  \sup_{u\in\A}\av{A_u(x)}_x,
\]
which can be smaller. We must therefore explain how to
realize these \(x\)-dependent choices, up to an arbitrarily
small error, using a single admissible polynomial
in \eqref{defB}.

The proof follows the familiar procedure of continuing a martingale
differently on different atoms. In our setting a rapidly oscillating variable
supplies the second copy of the torus. The frequency separation argument goes back to Bourgain
\cite[Lemma~1]{Bourgain}. We give the details here for
the vector Riesz transform.

\subsection{Combining two scales}

Fix \(u_1,\ldots,u_J\in\A\) and real trigonometric
polynomials \(a_1,\ldots,a_J\) on the first torus.
Define
\[
  G(x,y)=\sum_{j=1}^J a_j(x)u_j(y),
  \qquad x,y\in\T^2.
\]
We now introduce an auxiliary variable \(t\in\T^2\)
and consider the trigonometric polynomial
\[
  F_M(t)=f(t)+G(t,Mt),
  \qquad M\in\mathbb N.
\]
The two independent variables \(x\) and \(y\) have thus
been replaced by a single variable running at two
different speeds.

Under this substitution, a product of characters
$e^{i\ell\cdot x}e^{ik\cdot y}$
becomes the single character
$e^{i(\ell+Mk)\cdot t}$.
Each \(k\) occurring in the Fourier expansion of \(G\)
is nonzero since each \(u_j\) has mean zero.
As only finitely many frequency pairs occur,
\(\ell+Mk\ne0\) for all sufficiently large \(M\).
Consequently \(F_M\in\A\).

Let \(R_y\) denote the Riesz transform acting in
the variable \(y\) alone. We have
\[
  (R_yG)(x,y)=\sum_{j=1}^J a_j(x)(Ru_j)(y).
\]
We wish to compare the action of the Riesz transform
in the auxiliary variable \(t\) on \(G(t,Mt)\)
with that of \(R_y\) on \(G(x,y)\).

By the homogeneity of the multiplier and its continuity
away from the origin, we have
\[
  m(\ell+Mk)=m(k+\ell/M)\longrightarrow m(k),
  \qquad k\ne0.
\]
Since only finitely many frequency pairs occur and the
corresponding Fourier coefficients of \(G\) are
independent of \(M\), the resulting error tends to
zero uniformly in \(t\). We obtain
\begin{equation}
  RF_M(t)=Rf(t)+(R_yG)(t,Mt)+o(1).
  \label{split}
\end{equation}

In particular, the slowly varying coefficients \(a_j\)
pass through the Riesz transform in the limit.

\subsection{Averaging and choosing the second test}
\running{Averaging and selection}

We next recover the two independent variables by
averaging in the auxiliary variable \(t\).

For every continuous function \(D\) on
\(\T^2\times\T^2\), we have
\[
  \av{D(t,Mt)}_t
  \longrightarrow
  \av{D(x,y)}_{x,y}.
\]
Indeed, for a character this follows by observing that
\[
  \av{e^{i(\ell+Mk)\cdot t}}_t=0
\]
unless \(\ell+Mk=0\). For all sufficiently large \(M\),
the only surviving term of a fixed trigonometric
polynomial is therefore its constant term.
Uniform approximation proves the assertion for \(D\).

We now use \(F_M\) as a test function in \eqref{defB},
obtaining
\[
  B(s,v)\ge
  \av{P(s+F_M(t),v+RF_M(t))}_t.
\]
The error in \eqref{split} passes through \(P\) by
uniform continuity on bounded sets. Applying the
preceding averaging identity and letting \(M\to\infty\)
gives
\begin{equation}
 B(s,v)\ge
 \av{P\big(X(x)+(G(x,y),(R_yG)(x,y))\big)}_{x,y}.
 \label{twocopies}
\end{equation}

\lead{Finitely many choices}
Partition the first torus into measurable sets \(E_j\) by assigning each
\(x\) to the first \(j\) for which \(A_{u_j}(x)=\max_{i\le J}A_{u_i}(x)\).
We would like \(G(x,y)=u_j(y)\) on \(E_j\). For this, take the weights
\(a_j\) in \eqref{twocopies} to be product Fej\'er means of
\(\mathbf1_{E_j}\). They lie in \([0,1]\) and converge in \(L^1\) to the
indicators, hence almost everywhere along a common subsequence.

The limit in \(M\) has already been taken for each fixed collection of
weights. In \eqref{twocopies}, \(R_yG=\sum_j a_j(x)Ru_j(y)\). Thus both
terms converge to the selected pair, with a bound depending only on
the fixed tests. Bounded convergence yields
\[
             B(s,v)\ge\av{\max_{1\le j\le J} A_{u_j}(x)}_x .
\]

\lead{All choices}
Enumerate the polynomials with rational sine and cosine coefficients,
starting with \(u_1=0\). They give the full supremum, since the
average defining \(A_u(x)\) is continuous in the coefficients on each
finite frequency set. The maxima increase to \(B(X(x))\). They dominate
\(A_{u_1}(x)=P(X(x))\), an integrable function. Subtract that term and
apply monotone convergence. This proves Lemma~\ref{loclemma}.
\hfill\(\square\)

\subsection{Limits of perturbations}\label{fatou}
Suppose \((f_j,Rf_j)\to(a,b_0)\) in \(L^p\), with \(f_j\in\A\).
Pass to a subsequence converging almost everywhere. Put
\(D_0(t,w)=B(t,w)+K^p|t|^p\). This function is nonnegative and lower
semicontinuous. Fatou's lemma and \eqref{L} give
\begin{align*}
 \av{D_0(s+a,v+b_0)}
 &\le\liminf_j\av{D_0(s+f_j,v+Rf_j)}\\
 &\le B(s,v)+K^p\av{|s+a|^p},
\end{align*}
where we used \(\|s+f_j\|_p\to\|s+a\|_p\). Subtracting the finite last
term gives \[\av{B(s+a,v+b_0)}\le B(s,v).\]

\section{One-dimensional perturbations}\label{analytic}
\running{One-dimensional perturbations}
We now apply \eqref{L} to functions \(f\in\A\) that
depend only on the first coordinate \(x_1\).
Their Riesz vectors are parallel to \(e_1\). This leaves two real
numbers to keep track of, the scalar coordinate and the signed
component of the vector along \(e_1\).

\subsection{The Bellman function in one complex variable}\label{encoding}
We identify the pair \((s,a e_1)\), where \(s,a\in\R\),
with the complex number \(z=s-ia\). Accordingly, we define
\[
  \E(z)=B(\re z,-\im z\,e_1).
\]
The minus sign matches our multiplier \(i\,\mathrm{sgn}(k_1)\) on
the first axis. To see how this works, let \(F\) be an analytic
polynomial on the unit disc \(\D\), with \(F(0)=z\). Write
\[
 F(\zeta)=z+\sum_{j=1}^m c_j\zeta^j,\qquad
 f(x_1,x_2)=\re\big(F(e^{ix_1})-z\big).
\]
We shall apply \eqref{L} at the point
\((\re z,-\im z\,e_1)\).
Subtracting \(z=F(0)\) in the definition of \(f\)
ensures that \(f\) has mean zero. For each \(j>0\), applying the two-dimensional Riesz
transform gives
\[
 R\big(\re(c_j e^{ijx_1})\big)
 =\frac{i}{2}\big(c_j e^{ijx_1}
 -\overline{c_j}e^{-ijx_1}\big)e_1
 =-\im(c_j e^{ijx_1})\,e_1.
\]
 Consequently
\[
 (\re z+f,-\im z\,e_1+Rf)
       =\big(\re F(e^{ix_1}),-\im F(e^{ix_1})\,e_1\big).
\]

We now apply \eqref{L} at the point
\((\re z,-\im z\,e_1)\) with the function \(f\)
defined above. Since both \(f\) and \(Rf\) depend
only on the first coordinate, the average over
\(\T^2\) reduces to an average over \(\T\).
Recalling the definition of \(\E\), we obtain
\begin{equation}
            \E(z)\ge\av{\E(F(e^{it}))}_t,\qquad F(0)=z .
            \label{disc}
\end{equation}
We can now extend \eqref{disc} beyond analytic polynomials.
Suppose that \(F_j\) are analytic polynomials with
\(F_j(0)=z\) and that
\[
  F_j(e^{it})\longrightarrow F(e^{it})
  \qquad\text{in } L^p(\T).
\]
Since convergence in \(L^p\) implies convergence of
both the real and imaginary parts in \(L^p\), the
corresponding pairs converge in \(L^p\) as well.
By \sect{fatou}, inequality \eqref{disc} therefore
continues to hold for \(F\).

\subsection{The values on the unit circle}
Put \(b(\theta)=\E(e^{i\theta})\). By the homogeneity of $B$ and the inequality \(B\ge P\),
\begin{equation}
 \E(re^{i\theta})=r^p b(\theta)\quad(r>0),\qquad
 b(\theta)\ge\psi(\theta):=|\sin\theta|^p-K^p|\cos\theta|^p .
 \label{obstacle}
\end{equation}
Thus \(\psi\) is the corresponding obstacle for \(b\)
on the unit circle.
Taking \(F(\zeta)=\zeta\) in \eqref{disc} gives
\(\av{b(t)}_t\le\E(0)=0\). Since \(\psi\) is bounded below, \(b\in L^1\).
At this stage we know finiteness almost everywhere.

\section{How the obstacle determines the values on an arc}\label{rigid}
\running{The sector comparison}
Only three properties of \(\E\) will matter here. These are the
inequality \eqref{disc} with its \(L^p\) extension established in Subsection~\ref{encoding}, homogeneity as in
\eqref{obstacle}, and the lower bound on \(b\). We isolate the part of
the argument that is independent of the particular obstacle.

\begin{lemma}[Critical arc]\label{arclemma}
Let \(p>1\) and \(h=\pi/(2p)\). Suppose that a Borel measurable, positively
\(p\)-homogeneous function \(\E:\C\to\R\cup\{+\infty\}\) vanishes at zero
and satisfies \eqref{disc} for analytic polynomials and their \(L^p\)
boundary limits with fixed center. Suppose
\(b(\theta)=\E(e^{i\theta})\ge\psi(\theta)\), where \(\psi\) is continuous,
even and \(2\pi\)-periodic, with \(\psi(h)=0\) and differentiable at \(h\).
Then
\[
             b(\theta)=-\frac{\psi'(h)}p\cos(p\theta),
                       \qquad -h<\theta<h .
\]
\end{lemma}

\subsection{Putting the boundary on two rays}
Fix \(-\pi/2<\alpha<\theta<\beta<\pi/2\) with
\(\beta-\alpha<\pi/p\). Our aim is to bound \(b(\theta)\) from below
using just \(b(\alpha)\) and \(b(\beta)\). In \eqref{disc} we therefore
want \(F(0)=e^{i\theta}\) and all boundary values, up to a null set,
on the rays of angles \(\alpha\) and \(\beta\).

Write
\[
 m_0=\frac{\alpha+\beta}{2},\qquad d=\frac{\beta-\alpha}{\pi},
 \qquad u+iv_0=\exp\!\left(i\frac{\theta-m_0}{d}\right).
\]
Since \(|\theta-m_0|<d\pi/2\), we have \(u>0\). Define
\begin{equation}
 F(\zeta)=e^{im_0}\left(u\frac{1+\zeta}{1-\zeta}+iv_0\right)^d .
 \label{map}
\end{equation}
\begin{center}
\begin{tikzpicture}[>=Stealth,font=\small,scale=.98]
  \draw[ocean,thick,fill=wash] (0,0) circle (.94);
  \fill[ink] (0,0) circle (1.7pt) node[below] {\(0\)};
  \fill[rust] (.94,0) circle (1.6pt) node[below right] {\(1\)};
  \draw[->,muted] (1.33,0)--(3.77,0)
         node[midway,above] {\(\displaystyle w=u\frac{1+\zeta}{1-\zeta}+iv_0\)};
  \begin{scope}[shift={(4.1,0)}]
    \fill[wash] (0,-1.06) rectangle (2.12,1.06);
    \draw[thick,ocean] (0,-1.06)--(0,1.06);
    \draw[pale] (-.15,0)--(2.12,0);
    \draw[muted,dashed] (0,0)--(21:1.04);
    \fill[ink] (21:1.04) circle (1.7pt) node[above] {\(u+iv_0\)};
  \end{scope}
  \draw[->,muted] (6.65,0)--(8.42,0) node[midway,above] {\(e^{im_0}w^d\)};
  \begin{scope}[shift={(9.0,0)}]
    \fill[wash] (0,0)--(-20:2) arc (-20:38:2)--cycle;
    \draw[thick,ocean] (-20:2) node[right] {\(\alpha\)} --(0,0)--(38:2) node[right] {\(\beta\)};
    \draw[dashed,muted] (0,0)--(15.77:1.36);
    \fill[ink] (15.77:1.36) circle (1.7pt) node[right]{\(e^{i\theta}\)};
  \end{scope}
\end{tikzpicture}
\end{center}
The quotient maps the disc onto the right half-plane and sends \(0\)
to \(1\). Dilation by \(u\) and translation by \(iv_0\) preserve that
half-plane and send \(1\) to \(u+iv_0\). The power multiplies angles
by \(d\), and the last rotation adds \(m_0\). In particular
\(F(0)=e^{im_0}e^{i(\theta-m_0)}=e^{i\theta}\).

For \(\zeta=e^{it}\ne1\) the quotient is \(i\cot(t/2)\). The quantity
inside the power is therefore purely imaginary. Except at its zero
and pole, its argument is \(\pm\pi/2\), giving exactly the two angles
\(m_0\pm d\pi/2=\beta,\alpha\), respectively.

\subsection{The opening angle and the two weights}
\running{The two weights}
\lead{Why the sector must be smaller than the critical one}
The map in \eqref{map} has a singularity at \(1\). 
For \(1/2<r<1\) and \(0<|t|\le\pi\), we have
\[
 |1-re^{it}|^2
 =(1-r)^2+4r\sin^2(t/2)
 \ge \frac{2t^2}{\pi^2},
\]
since \(|\sin(t/2)|\ge |t|/\pi\).
Together with \(|1+re^{it}|\le 2\), this gives
by \eqref{map}
\[
 |F(re^{it})|^p\le \sqrt2\pi(1+|t|^{-dp}).
\]
The right side is integrable precisely when \(dp<1\), which is the
restriction \(\beta-\alpha<\pi/p\). Dominated convergence now gives
\(L^p\) convergence to the boundary function. For each fixed \(r<1\)
the Taylor polynomials of \(F(r\,\cdot)\) converge uniformly on the
closed disc and have constant term \(e^{i\theta}\). Choosing successively
\(r\) close to \(1\) and a sufficiently long Taylor polynomial gives
the approximation required in \eqref{disc}.

\lead{Computing the weights}
Let \(E_\gamma\) be the portion of the boundary on which \(F\) has
argument \(\gamma\), where \(\gamma=\alpha\) or \(\beta\). Put
\[
       w_\gamma=\av{\mathbf1_{E_\gamma}(t)|F(e^{it})|^p}_t .
\]
The weights include the radial factor because \(\E\) is homogeneous
of degree \(p\). Consequently \eqref{disc} gives
\(b(\theta)\ge w_\alpha b(\alpha)+w_\beta b(\beta)\).

We can find both weights without integrating the boundary
parametrization. The sector lies in the right half-plane, so \(F^p\)
is holomorphic. Apply the mean value identity on \(|\zeta|=r\). Since
\(|F(re^{it})^p|=|F(re^{it})|^p\), the estimate
above allows us to pass to the boundary by dominated
convergence. This gives
\[
 e^{ip\theta}=F(0)^p
    =\av{F(e^{it})^p}_t
    =w_\alpha e^{ip\alpha}+w_\beta e^{ip\beta}.
\]
Multiplying by \(e^{-ip\alpha}\) and taking imaginary parts eliminates
\(w_\alpha\). Multiplication by \(e^{-ip\beta}\) eliminates \(w_\beta\).
The resulting identities are
\[
  w_\alpha=\frac{\sin p(\beta-\theta)}{\sin p(\beta-\alpha)},
  \qquad
  w_\beta=\frac{\sin p(\theta-\alpha)}{\sin p(\beta-\alpha)} .
\]
Substitution into the inequality for \(b\) gives the comparison
\begin{equation}
 b(\theta)\ \ge\
 \frac{b(\alpha)\sin p(\beta-\theta)+b(\beta)\sin p(\theta-\alpha)}
      {\sin p(\beta-\alpha)} .
 \label{compare}
\end{equation}
Both weights are strictly positive. If an endpoint value is infinite,
the comparison forces \(b(\theta)=+\infty\) as well. Since \(\E(z)\ge -\|\psi\|_\infty |z|^p\) and
\(F\in L^p(\T)\), the negative part of the integrand
in \eqref{disc} is integrable.

\subsection{Contact and the two bounds}\label{squeeze}
\running{Contact at the critical angle}
We now use \(2h=\pi/p\). At exactly this opening the denominator
in \eqref{compare} vanishes. We approach it through smaller openings.

\lead{Contact at \(h\)}
As in \sect{analytic}, the test \(F(\zeta)=\zeta\) gives \(b\in L^1\).
Choose \(\theta_0\in(-h,h)\) with \(b(\theta_0)\) finite. In
\eqref{compare} take \(\alpha=-h+\delta\), \(\beta=h\), with
\(\delta>0\) small. Positivity of the weights gives finiteness at
both endpoints. Using \(b\ge\psi\) on the left ray yields
\[
 b(\theta_0)\sin(p\delta)
   \ge\psi(-h+\delta)\sin p(h-\theta_0)
       +b(h)\sin p(\theta_0+h-\delta).
\]
The left side tends to zero, as does the first term on the right
because \(\psi(-h)=0\). The coefficient of \(b(h)\) tends to
\(\cos(p\theta_0)>0\). Thus \(b(h)\le0\), while \(b(h)\ge\psi(h)=0\).
We have proved \(b(h)=0\).

\lead{A fixed interior angle}
Fix \(-h<\theta<h\). We use \eqref{compare} twice. The colored
intervals below show the sector openings, with a dot at the angle
where the comparison is evaluated.
\begin{center}
\begin{tikzpicture}[x=1cm,y=1cm,font=\small]
 \foreach \y in {0,1.18}{
  \draw[pale,thick] (0,\y)--(9.2,\y);
  \foreach \x in {0.6,8.0} \draw[muted] (\x,\y-.08)--(\x,\y+.08);
 }
 \node[anchor=east,ocean] at (-.14,1.18) {lower bound};
 \node[anchor=east,rust] at (-.14,0) {upper bound};
 \draw[very thick,ocean] (1.24,1.18)--(7.36,1.18);
 \draw[very thick,rust] (3.4,0)--(8.64,0);
 \foreach \x in {1.24,7.36} \draw[thick,ocean] (\x,1.07)--(\x,1.29);
 \foreach \x in {3.4,8.64} \draw[thick,rust] (\x,-.11)--(\x,.11);
 \fill[ocean] (3.4,1.18) circle (2.1pt);
 \fill[rust] (8,0) circle (2.1pt);
 \node[above,ocean] at (1.24,1.28) {\(-h+\delta\)};
 \node[above,ocean] at (7.36,1.28) {\(h-\delta\)};
 \node[above,ocean] at (3.4,1.24) {\(\theta\)};
 \node[below,muted] at (.6,1.11) {\(-h\)};
 \node[below,muted] at (8,1.11) {\(h\)};
 \node[below,muted] at (.6,-.07) {\(-h\)};
 \node[below,rust] at (3.4,-.08) {\(\theta\)};
 \node[above,rust] at (8,.05) {\(h\)};
 \node[below,rust] at (8.64,-.08) {\(h+\delta\)};
\end{tikzpicture}
\end{center}
For the lower bound, replace both endpoint values by \(\psi(h-\delta)\)
using evenness of \(\psi\). The sum of the two sines in the numerator
is particularly simple because \(ph=\pi/2\). Indeed,
\begin{align*}
 &\sin p(h-\delta-\theta)+\sin p(\theta+h-\delta)\\
 &\qquad=2\sin p(h-\delta)\cos(p\theta)
       =2\cos(p\delta)\cos(p\theta).
\end{align*}
The denominator is \(\sin(2p\delta)=2\sin(p\delta)\cos(p\delta)\).

For the upper bound, evaluate at \(h\), where the value is zero.
The endpoints are now \(\theta\) and \(h+\delta\). This is admissible
when \(\delta<\min\{\theta+h,\pi/2-h\}\). Clearing the denominator gives
\(0\ge b(\theta)\sin(p\delta)+\psi(h+\delta)\cos(p\theta)\).
Together these bounds give
\[
 \frac{\psi(h-\delta)}{\sin(p\delta)}\cos(p\theta)
 \ \le\ b(\theta)\ \le\
 -\frac{\psi(h+\delta)}{\sin(p\delta)}\cos(p\theta).
\]
Both sides tend to \(-\psi'(h)\cos(p\theta)/p\). This proves
Lemma~\ref{arclemma} pointwise throughout the open arc.\hfill\(\square\)

\lead{The role of the constant}
The opening \(2h\) was fixed by homogeneity. It is the equality
\(\psi(h)=0\) that forces contact there. For the obstacle in
\eqref{obstacle}, increasing \(K\) would make \(\psi(h)<0\) and this
argument would no longer determine \(b\).

\section{Returning to the Riesz vector}\label{conclude}
\running{The cone formula and the contradiction}
\begin{proof}[Proof of Proposition~\ref{necessary}]
Resume the notation of \sect{shift}. For the obstacle in
\eqref{obstacle}, \(K=\tan h\) gives \(\psi(h)=0\), while \(ph=\pi/2\)
makes \(h\) the endpoint of the critical arc. Differentiating the
obstacle gives
\[
 c:=\frac{\psi'(h)}p
   =\sin^{p-1}h\cos h+K^p\cos^{p-1}h\sin h
   =\frac{\sin^{p-1}h}{\cos h}>0 .
\]
For \(p=3/2\) this is \(\sqrt{2\sqrt3}\). Lemma~\ref{arclemma} gives
\(b(\theta)=-c\cos(p\theta)\) whenever \(|\theta|<h\).

Let \((s,v)\in\mathcal C_K\) and set \(z=s+i|v|=r e^{i\theta}\).
By rotation invariance, \(B(s,v)=B(s,-|v|e_1)=\E(z)\).
Since \(0\le\theta<h\), homogeneity and the formula for \(b\) imply
\begin{equation}
      B(s,v)=-c\,\re\big[(s+i|v|)^p\big],
      \qquad s>0,\quad |v|<Ks .
      \cmark{C}\label{C}
\end{equation}
In particular \(B(1,0)=-c\). Apply \eqref{L} at \((1,0)\) with the
test \(g\) from Proposition~\ref{necessary}. Its pointwise assumptions
put every shifted pair in the same cone. Thus
\[
 -c=B(1,0)\ \ge\ \av{B(1+g,Rg)}
       =-c\,\av{\re[(1+g+i|Rg|)^p]}.
\]
Division by the negative number \(-c\) reverses the inequality.
This is exactly \eqref{S}.
\end{proof}
\begin{proof}[Proof of Theorem~\ref{main}]
If \(N_{3/2,n}\le\sqrt3\), Proposition~\ref{necessary} applies.
Take \(g=\eps f\) with the three cosines of \sect{test}.
For all sufficiently small negative \(\eps\) the cone conditions hold,
yet \eqref{sign} gives \(I(\eps)<1\). This contradicts \eqref{S}.
\end{proof}

\section{The remaining exponents below two}\label{extension}
\running{The conclusion and the other exponents}
\begin{corollary}\label{smallp}
If \(n\ge2\) and \(1<p<2\), then
\(N_{p,n}>\tan(\pi/(2p))=\cot(\pi/(2p'))\), where \(p'=p/(p-1)\).
\end{corollary}
\begin{proof}
Set \(h=\pi/(2p)\) and \(K=\tan h\). We still have \(h<\pi/2\),
\(\psi(h)=0\) and \(c>0\). The preceding proof of \eqref{S} under
\eqref{H} therefore applies without change. For the very same \(f\),
\eqref{expansion} now gives
\[
 I(\eps)=1+\binom{p}{3}\tfrac32(1-\sqrt2)\eps^3+O_p(\eps^4).
\]
Since \(p(p-1)(p-2)/6<0\), the cubic coefficient remains positive.
A sufficiently small negative \(\eps\) again contradicts \eqref{S}.
\end{proof}

At \(p=2\) the cubic term vanishes, and Plancherel gives equality
in the original norm comparison. The requirement of two spatial
directions enters at the choice of frequencies in \sect{test}.

\clearpage
\section{The fourth power and the change of cone}\label{othercone}
\running{The change of cone}
\begin{theorem}\label{fourth}
For every integer \(n\ge2\),
\[
                         N_{4,n}>\cot(\pi/8)=1+\sqrt2 .
\]
\end{theorem}
Why do we need a second argument? The adjoint of \(R\) sends a vector
\(G\) to the scalar \(-\sum_j R_jG_j\). Duality therefore gives us
the norm of a different operator at the conjugate exponent.
We can still use the Bellman function in \eqref{defB} with the new
values of \(p,K\). The question is how to contradict \eqref{L}.

\subsection{Which coordinate should we put on the real axis?}
At \(p=4\) the conjectured constant is \(\cot(\pi/8)=1+\sqrt2\).
Recall that the obstacle \(P(s,v)=|v|^p-K^p|s|^p\) vanishes when
\(|v|=K|s|\). On the plane \(v=\eta e_1\) these are two straight
lines. To apply Lemma~\ref{arclemma}, we want two rays making an angle
\(h=\pi/(2p)\) with the positive real axis.

For \(p=3/2\) we measured this angle from the scalar axis, since
\(K=\tan h\). Now \(K=\cot h\), so the angle from the vector axis
is \(h\). This explains both the change of coordinates and the new
choice of the point at which to apply \eqref{L}.

\begin{center}
\begin{tikzpicture}[x=1.05cm,y=1.05cm,>=Stealth,font=\small]
 \begin{scope}
  \fill[wash] (0,0)--(1.11,1.923)--(2.42,1.923)--(2.42,-1.923)--(1.11,-1.923)--cycle;
  \draw[ocean,thick] (1.11,1.923)--(0,0)--(1.11,-1.923);
  \draw[muted,->] (-1.68,0)--(2.68,0) node[right] {\(s\)};
  \draw[muted,->] (0,-2.14)--(0,2.18) node[above] {\(\eta\)};
  \draw[ocean,thick] (.63,0) arc(0:60:.63);
  \node[ocean] at (30:1) {\(h\)};
  \fill[rust] (1.47,0) circle (2pt) node[below=2pt] {\((1,0)\)};
  \node at (.3,-2.58) {\(p=3/2,\quad h=\pi/3\)};
 \end{scope}
 \begin{scope}[shift={(6.65,0)}]
  \foreach \s in {1,-1}{
   \fill[wash] (0,0)--(.797,\s*1.923)--(-.797,\s*1.923)--cycle;
   \draw[ocean,thick] (.797,\s*1.923)--(0,0)--(-.797,\s*1.923);
  }
  \draw[muted,->] (-2.05,0)--(2.3,0) node[right] {\(s\)};
  \draw[muted,->] (0,-2.14)--(0,2.18) node[above] {\(\eta\)};
  \draw[ocean,thick] (67.5:.84) arc(67.5:90:.84);
  \node[ocean] at (78.75:1.115) {\(h\)};
  \fill[rust] (0,1.47) circle (2pt);
  \draw[rust,thin] (.08,1.47)--(.98,1.47) node[right] {\((0,1)\)};
  \node at (.1,-2.58) {\(p=4,\quad h=\pi/8\)};
 \end{scope}
\end{tikzpicture}
\end{center}
The axes are the same in both drawings. The marked points represent
\((1,0)\) and \((0,e_1)\) in \(\R\times\R^2\). On the right, the
two shaded sectors correspond to the same condition \(|v|>K|s|\),
by the rotational invariance of \(B\).

In the left drawing we used \(s+i|v|\). The right drawing suggests
\(|v|+is\). In particular the shift by one will now be in the first
component of the vector. To justify this change we first have to
recover the analytic functions used in \sect{encoding}.

\subsection{The new shifted inequality}\label{upper-shift}
\running{The new shifted inequality}
We give this step for all \(p>2\). Put \(h=\pi/(2p)\), \(K=\cot h\).
For \(f\) with \(|e_1+Rf|>K|f|\) everywhere, set
\[
  \mathcal J_p(f)=
    \av{\re\!\left[\big(|e_1+Rf|+if\big)^p\right]} .
\]
\begin{proposition}\label{upper-necessary}
Assume \eqref{H} with these parameters. For every smooth real
mean-zero function \(f\) on \(\T^2\) satisfying \(|e_1+Rf|>K|f|\)
everywhere, we have
\begin{equation}
                      \mathcal J_p(f)\le 1 .
                      \cmark{S\textsubscript{+}}\label{Splus}
\end{equation}
\end{proposition}
\begin{proof}
Use \(B\) from \eqref{defB} at the present \(p,K\). By
\S\S\ref{transfer}--\ref{loc} we have \(B(0,0)=0\), rotation
invariance, homogeneity and \eqref{L}. Following the right-hand
drawing, identify the pair \((s,\eta e_1)\) with \(z=\eta+is\).
Accordingly, put
\[
             \E_+(z)=B(\im z,\re z\,e_1).
\]
For an analytic polynomial \(F\) with \(F(0)=z\), take
\(u(x_1,x_2)=\im(F(e^{ix_1})-z)\). On the first coordinate axis our
multiplier sends \(\sin(jx_1)\) to \(\cos(jx_1)e_1\) for \(j>0\).
The same multiplier sends \(\cos(jx_1)\) to \(-\sin(jx_1)e_1\).
Thus \(Ru=\re(F(e^{ix_1})-z)e_1\). In particular
\[
  \big(\im z+u,\re z\,e_1+Ru\big)
       =\big(\im F(e^{ix_1}),\re F(e^{ix_1})\,e_1\big).
\]
Applying \eqref{L} at
\((\im z,\re z\,e_1)\) gives \eqref{disc} for \(\E_+\).
Its extension to \(L^p\) boundary limits with fixed center follows
exactly as in \sect{encoding}.

This time the obstacle on the unit circle is
\[
  \psi_+(\theta)=|\cos\theta|^p-K^p|\sin\theta|^p.
\]
We have \(\E_+(e^{i\theta})\ge\psi_+(\theta)\) by \(B\ge P\).
Since \(K=\cot h\), we have \(\psi_+(h)=0\) and
\[
  -\frac{\psi_+'(h)}p=\cos^{p-1}h\sin h+K^p\sin^{p-1}h\cos h
       =\frac{\cos^{p-1}h}{\sin h}=:c_+>0 .
\]
Lemma~\ref{arclemma} gives \(\E_+(e^{i\theta})=c_+\cos(p\theta)\)
for \(|\theta|<h\). If \(|v|>K|s|\), the point \(|v|+is\) has
argument in this interval. Hence
\begin{equation}
       B(s,v)=c_+\,\re\big[(|v|+is)^p\big],\qquad |v|>K|s|.
       \cmark{C\textsubscript{+}}\label{Cplus}
\end{equation}
Apply \eqref{L} at \((0,e_1)\). Smooth \(f\) is allowed by
\sect{fatou}, since the Fourier truncations of \(f\) and \(Rf\)
converge uniformly. By the cone condition we can use \eqref{Cplus}
on both sides, obtaining
\[
   c_+=B(0,e_1)\ge\av{B(f,e_1+Rf)}=c_+\mathcal J_p(f).
\]
Here we divide by a \emph{positive} constant. This accounts for
the reversal of the inequality compared with \eqref{S}.
\end{proof}

\section{Where should we start the perturbation?}\label{start}
\running{The constant function}
We return to \(p=4\), \(K=1+\sqrt2\), and write \(\mathcal J=\mathcal J_4\).
The fourth power has the advantage that
\[
  \re\big[(|v|+is)^4\big]=|v|^4-6|v|^2s^2+s^4.
\]
We seek a mean-zero \(f\) for which \(\mathcal J(f)>1\), keeping
\(|e_1+Rf|>K|f|\) throughout. The most immediate starting point is
\(f=0\), where we have equality. What happens if we try the three
cosines of \sect{test} again?

\subsection{The cost of using the second coordinate}
Let \(g\) be any smooth real mean-zero function on \(\T^2\). Write
\(A=R_1g\), \(B_2=R_2g\). Then
\[
      |e_1+\eps Rg|^2=1+2\eps A+\eps^2(A^2+B_2^2).
\]
In the square of this expression, the coefficient of \(\eps^2\) is
\(4A^2+2(A^2+B_2^2)\). The term
\(-6|e_1+\eps Rg|^2\eps^2g^2\) contributes \(-6g^2\) at the same
order. Since \(\av A=0\), we have
\[
 \mathcal J(\eps g)=1+\eps^2\av{6A^2+2B_2^2-6g^2}+O_g(|\eps|^3).
\]
Now use \(\av{g^2}=\av{A^2+B_2^2}\). We obtain
\begin{equation}
 \mathcal J(\eps g)
   =1-4\eps^2\av{(R_2g)^2}+O_g(|\eps|^3).
 \label{constant-four}
\end{equation}
In \sect{test} the entire quadratic term vanished. Here, as soon
as \(g\) depends on the second coordinate, it is strictly negative.
Indeed, each frequency \(k\) with \(k_2\ne0\) has nonzero multiplier
\(ik_2/|k|\) in \(R_2\). For any such fixed \(g\), both signs of a
small perturbation therefore give \(\mathcal J(\eps g)<1\).

For the three cosines \(f\) of \sect{test}, for example,
\[
 R_2 f=-\sin y-\frac{1}{\sqrt2}\sin(x+y),\qquad
 \av{(R_2 f)^2}=\frac12+\frac14=\frac34 .
\]
Thus \(\mathcal J(\eps f)=1-3\eps^2+O(|\eps|^3)\).
The cubic term that decided the sign below two has no chance to
do so here.

\lead{What the computation suggests}
The quadratic term vanishes in all directions depending on the first
coordinate alone. This suggests moving first in one of these directions.
If we can keep equality throughout this first move, we can ask the
same question about the second coordinate at a \emph{nonconstant}
function. The coefficients in the new quadratic term will then vary
with the first coordinate as well.

\subsection{A family of nonconstant equality cases}\label{basecase}
\running{The starting point}
Let \(Z\) be analytic in a neighborhood of the closed unit disc, with
\(Z(0)=1\) and \(|\arg Z|<\pi/8\) there. Write
\[
                    Z(e^{it})=V(t)+iS(t).
\]
Here \(V\) and \(S\) are real, \(\av V=1\) and \(\av S=0\). The angle
condition says \(V>K|S|\). Use coordinates \((x,y)\) on \(\T^2\) and
let \(N\ge1\) be an integer. Put
\[
             f_0(x,y)=S(Nx).
\]
Why use the imaginary part? For each positive Fourier mode the
multiplier on the first axis still has value \(i e_1\) when the
frequency is multiplied by \(N\). As in \sect{upper-shift}, this gives
\[
      Rf_0=(V(Nx)-1,0),\qquad e_1+Rf_0=(V(Nx),0).
\]
Since \(V>0\), taking the length of the last vector gives exactly \(V(Nx)\).
Thus the complex number inside the fourth power is \(Z(e^{iNx})\).
The variable \(Nx\) is uniform on the circle, so the mean value identity gives
\begin{equation}
         \mathcal J(f_0)=\re\av{Z(e^{it})^4}_t=\re[Z(0)^4]=1 .
         \label{eqcase}
\end{equation}
This is equality in the shifted inequality \eqref{Splus}.

\lead{Choosing \(Z\)}
We want the argument of \(Z\) to come close to the sides of the
sector while the function stays smooth. We use
\begin{equation}
 Y(z)=\frac{1}{1-rz},\qquad Z=Y^a,\qquad
             0<r<1,\quad 0<a<\frac14 .
 \label{YZ}
\end{equation}
The disc \(1-r\D\) lies in the right half-plane. Its reciprocal
does too, and the power \(a\) gives \(|\arg Z|<a\pi/2<\pi/8\).
Both functions are analytic past the unit circle and take value
\(1\) at zero. In particular, if
\(Y(e^{it})=|Y(e^{it})|e^{i\phi(t)}\), we have
\[
  V=|Y|^a\cos(a\phi),\qquad S=|Y|^a\sin(a\phi),\qquad
  \frac{|S|}{V}=|\tan(a\phi)|<\tan(\pi/8)=\frac{1}{K}.
\]

For a fixed \(r\), the quantity \(V-K|S|\) has a strictly positive
minimum. We can therefore perturb \(f_0\) a little in any smooth
direction and still remain in the cone. We shall let \(r\) approach
\(1\) only after computing the coefficient of the perturbation.
The role of \(N\) is to let us vary the speed in \(x\) while keeping
the frequency in \(y\) fixed.

\section{A variation in the second coordinate}\label{variation}
\running{Choosing the perturbation}
\subsection{Prescribing the two components}
Write \(f_\eps=f_0+\eps g\). There are three functions to keep
track of in \(\mathcal J(f_\eps)\), namely \(g,R_1g,R_2g\).
The second Riesz component vanished at \(f_0\). We want to see
exactly how it enters the length of the new vector.

A convenient way to prescribe the vector is to start with a real
potential \(u\) on the torus. Taking \(g=(-\Delta)^{1/2}u\) gives
\(Rg=\nabla u\), since the symbols at \(k\ne0\) multiply to \(ik\).
At \(k=0\) both sides vanish. One cosine in the new variable suffices.
Put \(t=Nx\) and take
\begin{equation}
 u(x,y)=w(t)\cos y,\qquad g=(-\Delta)^{1/2}u,
 \qquad f_\eps(x,y)=S(t)+\eps g(x,y).
 \label{potential}
\end{equation}
For the moment \(w\) is any real smooth function of mean zero on
the circle. The derivative \(w'\) is taken in \(t\). We have
\[
                Rg=(Nw'(t)\cos y,-w(t)\sin y).
\]
To recover \(g\) itself, notice that a mode \(e^{ikt}\) of \(w\)
produces the two frequencies \((Nk,1)\) and \((Nk,-1)\) of \(u\).
They have the same length \(\sqrt{1+N^2k^2}\). Define the operator
\(L_N\) on the circle by
\[
       \widehat{L_N w}(k)=\sqrt{1+N^2k^2}\,\widehat w(k).
\]
Thus \(g=(L_Nw)(t)\cos y\), which in particular has mean zero.

\begin{center}
\begin{tikzpicture}[x=1.67cm,y=.75cm,>=Stealth,font=\small]
 \draw[muted,->] (-3.46,0)--(3.55,0) node[right] {\(k_1\)};
 \draw[muted,->] (0,-1.46)--(0,1.56) node[above] {\(k_2\)};
 \foreach \j in {-1,1}{
    \draw[pale] (-3.32,\j)--(3.32,\j);
    \node[anchor=east,muted] at (-3.36,\j) {\(\j\)};
    \foreach \k in {-3,-2,-1,1,2,3}{
       \fill[ocean] (\k,\j) circle (2.05pt);
    }
    \draw[muted,fill=white] (0,\j) circle (2pt);
 }
 \foreach \k in {-3,-2,-1,1,2,3}{
    \draw[muted] (\k,.075)--(\k,-.075);
 }
 \node[below=1pt] at (-1,0) {\(-N\)};
 \node[below=1pt] at (-2,0) {\(-2N\)};
 \node[below=1pt] at (2,0) {\(2N\)};
 \draw[rust,thick,->] (0,0)--(2,1);
 \draw[rust,thick,->] (0,0)--(2,-1);
 \node[rust,above=2pt] at (2,1) {\((2N,1)\)};
 \node[rust,below=2pt] at (2,-1) {\((2N,-1)\)};
\end{tikzpicture}

{\small The open circles mark the two missing frequencies, since \(\av w=0\).}
\end{center}

\lead{The scalar and the vector together}
Suppressing the argument \(t=Nx\) on the right, we have obtained
\begin{equation}
 \begin{aligned}
           f_\eps&=S+\eps (L_Nw)\cos y,\\
      e_1+Rf_\eps&=(V+\eps Nw'\cos y,-\eps w\sin y).
 \end{aligned}
 \label{pairfour}
\end{equation}
For fixed \(r,N,w\), the gap in the cone condition decreases by at most
\(|\eps|(\|\,|Rg|\,\|_\infty+K\|g\|_\infty)\). By \sect{basecase}
it stays positive for all sufficiently small \(|\eps|\).
Since \(\mathcal J(f_0)=1\), hypothesis \eqref{H} now requires
\(\eps=0\) to be a local maximum of \(\mathcal J(f_\eps)\).

\subsection{The coefficient of \texorpdfstring{\(\eps^2\)}{epsilon squared}}\label{quadratic}
\running{The second variation}
We first take the length in \eqref{pairfour}. Write \(A=Nw'\cos y\)
and \(B_2=-w\sin y\). To see which squares occur, subtract the first
component from the length and rationalize. We get
\[
  \sqrt{(V+\eps A)^2+\eps^2 B_2^2}-(V+\eps A)
  =\frac{\eps^2 B_2^2}{\sqrt{(V+\eps A)^2+\eps^2 B_2^2}+V+\eps A}.
\]
The denominator is \(2V+O(\eps)\), with \(V\) bounded away from zero.
So only the square of the \emph{second} component contributes to
the quadratic term of the length.

To put the terms of degree one together, define
\[
       D=-i\frac{d}{dt},\qquad T_N=L_N+ND .
\]
Then \(iT_Nw=Nw'+iL_Nw\). Adding \(if_\eps\) to the length gives
\begin{equation}
 |e_1+Rf_\eps|+if_\eps
 = Z+i\eps (T_Nw)\cos y
      +\eps^2\frac{w^2}{2V}\sin^2 y+O(\eps^3).
 \label{powerinput}
\end{equation}
For fixed \(V,S,w,N\) the error is uniform in \(t\) and \(y\).

\lead{Taking the fourth power}
We can use the quadratic term once or the linear term twice.
The coefficient of \(\eps^2\) in the fourth power is therefore
\[
       2Z^3\frac{w^2}{V}\sin^2 y
         -6Z^2(T_Nw)^2\cos^2 y .
\]
The minus sign comes from \(i^2=-1\). In particular, \((T_Nw)^2\)
is a complex square. Explicitly,
\[
 (T_Nw)^2=(L_Nw-iNw')^2
       =(L_Nw)^2-N^2(w')^2-2iNw'L_Nw .
\]
We must keep the imaginary part until we have multiplied by \(Z^2\).

The linear term averages to zero in \(y\), and both squares of the
trigonometric functions average to \(1/2\). Taking real parts and
using \(\re(Z^3)/V=V^2-3S^2\), we obtain
\begin{align}
  \mathcal J(f_\eps)&=1+\eps^2 Q_{N,r}^{(4)}+O(\eps^4),\label{expand4}\\
  Q_{N,r}^{(4)}
    &=\av{(V^2-3S^2)w^2}-3\re\av{Z^2(T_Nw)^2} .
    \label{qfour}
\end{align}
The remaining averages are over \(t\). The cubic term vanishes
because translation by \(\pi\) in \(y\) interchanges \(\eps\) and
\(-\eps\), and \(\mathcal J(f_\eps)\) is a polynomial of degree at
most four. It suffices to find \(w,r,N\) with \(Q_{N,r}^{(4)}>0\).

\section{Separating the two signs of the frequency}\label{freqsign}
\running{Positive and negative frequencies}
Only the second average in \eqref{qfour} depends on \(N\). At first
sight taking \(N\) large seems to make this term large as well.
There is, however, a cancellation. The multiplier of \(T_N\) at
\(k\in\Z\) is
\[
             \tau_N(k)=\sqrt{1+N^2k^2}+Nk.
\]
For \(k>0\) the two values at \(k\) and \(-k\) have product one.
Thus \(\tau_N(k)\) grows like \(2Nk\), while \(\tau_N(-k)\)
decays like \(1/(2Nk)\). This distinction is useful precisely
because we have a complex square. A product of two positive modes has
frequency \(k+\ell>0\). Multiplying by \(Z^2\), whose frequencies are
nonnegative, cannot bring it to zero. If we had an absolute square,
conjugation would change the sum to a difference, and \(k-\ell\)
could vanish.

\subsection{The choice of \texorpdfstring{\(w\)}{w}}
To keep track of the two signs separately, take the real part of an
analytic function and subtract its mean. We use another power of the
function \(Y\) from \eqref{YZ},
\begin{equation}
      H=Y^b,\qquad w=\re H-1
          =\tfrac12\big((H-1)+\overline{H-1}\big),\qquad b>0.
      \label{choosew}
\end{equation}
Since \(H(0)=1\), this gives a smooth real \(w\) of mean zero.
The use of the same \(Y\) in \(Z\) and \(H\) will allow us to
combine their powers when we differentiate.

Write \(T_Nw=P_N+M_N\), where \(P_N\) contains the strictly positive
frequencies and \(M_N\) the strictly negative ones. For \(k>0\),
\[
 \widehat P_N(k)=\frac{\tau_N(k)}2\,\widehat H(k),
 \qquad
 \widehat M_N(-k)=\frac{\overline{\widehat H(k)}}{2\tau_N(k)} .
\]
On a function of mean zero, let \(D^{-1}\) divide the coefficient
at each nonzero \(k\) by \(k\) and give zero constant term.
As \(N\to\infty\) with \(r<1\) fixed, we have
\begin{equation}
 \frac{P_N}{N}\longrightarrow DH,\qquad
 NM_N\longrightarrow\frac14\,\overline{D^{-1}(H-1)} .
 \label{twolimits}
\end{equation}
Indeed, \(\tau_N(k)/(2N)\to k\) and \(N/(2\tau_N(k))\to1/(4k)\).
In the second limit we divide by the positive index \(k\) before
conjugating. Both limits are uniform since these two factors are
bounded by \(k+1\) and \(1/(4k)\), respectively, and the Fourier
coefficients of \(H\) decay exponentially for fixed \(r\).

\subsection{A mixed term of finite size}\label{mixedlimit}
\running{The mixed term}
In \eqref{qfour} the weight is \(Z^2=Y^{2a}\). We record the
calculation for \(Y^\mu\), since for other \(p\) only the exponent
of this weight will change.

\begin{lemma}\label{frequency-lemma}
Let \(H,w\) be as in \eqref{choosew}, let \(\mu>0\) and set \(d=\mu+b\).
For each fixed \(r<1\),
\begin{equation}
 \lim_{N\to\infty}\av{Y^\mu(T_Nw)^2}
     =\frac{b}{2d}\left(\av{Y^\mu |H|^2}-1\right).
 \label{mixedid}
\end{equation}
\end{lemma}
\begin{proof}
Expand the square as \(P_N^2+2P_NM_N+M_N^2\). As observed above,
\(\av{Y^\mu P_N^2}=0\) for every \(N\), since \(Y^\mu\) has only
nonnegative frequencies. The term with \(M_N^2\) tends uniformly to
zero. Writing the remaining product as \(2(P_N/N)(NM_N)\), we see
from \eqref{twolimits} that the limit on the left of \eqref{mixedid} is
\[
       \tfrac12\av{Y^\mu (DH)\,\overline{D^{-1}(H-1)}} .
\]
Here is the advantage of choosing two powers of the same function.
The chain rule gives
\[
       Y^\mu DH=bY^{\mu+b-1}DY=\frac{b}{d}D(Y^d).
\]
We can now move the derivative to the other factor. Indeed, periodic
integration by parts gives
\(\av{(DF)\overline G}=\av{F\overline{DG}}\) for \(D=-i\,d/dt\).
As \(DD^{-1}(H-1)=H-1\), our limit is
\[
  \frac{b}{2d}\av{Y^d\overline{(H-1)}}
  =\frac{b}{2d}\left(\av{Y^\mu|H|^2}-\av{Y^d}\right).
\]
Finally \(\av{Y^d}=Y(0)^d=1\) by analyticity.
\end{proof}

\lead{Returning to the fourth power}
Set \(\mu=2a\), so that \(d=2a+b\), and put \(\lambda=3b/(2d)\).
By \eqref{qfour} and the lemma,
\begin{equation}
 \begin{split}
 Q_r^{(4)}&:=\lim_{N\to\infty}Q_{N,r}^{(4)}\\
 &=\av{(V^2-3S^2)w^2}
       -\lambda\left(\av{\re(Z^2)|H|^2}-1\right).
 \end{split}
 \label{qrlim}
\end{equation}
If \eqref{Splus} holds, each \(Q_{N,r}^{(4)}\) is nonpositive.
Its limit must then also be nonpositive for every \(r<1\).

\lead{A check on the sign}
Take the starting function \(Z=1\) for a moment and allow any real
mean-zero \(w\). Since \(\tau_N(k)\tau_N(-k)=1\), we have
\[
  \av{(T_Nw)^2}=\sum_{k\ne0}\widehat w(k)\widehat w(-k)
                 =\av{w^2}.
\]
Formula \eqref{qfour} gives \(-2\av{w^2}\), in agreement with
\eqref{constant-four} since \(R_2g=-w\sin y\).

\section{Making the quadratic coefficient positive}\label{quarticsign}
\running{The choice of the exponents}
We have eliminated \(N\) from the calculation. We still have two
exponents at our disposal, \(a\) in the equality case \(Z=Y^a\)
and \(b\) in the perturbation \(H=Y^b\). We now choose them so that
the sign in \eqref{qrlim} can be read off from a single number.

\subsection{Which terms can grow as \texorpdfstring{\(r\to1\)}{r tends to 1}?}
Write
\[
  \rho=|1-re^{it}|,\qquad Y(e^{it})=\rho^{-1}e^{i\phi},
  \qquad -\pi/2<\phi<\pi/2 .
\]
Then \(V=\rho^{-a}\cos(a\phi)\) and \(S=\rho^{-a}\sin(a\phi)\).
Since \(\cos^2 u-3\sin^2 u=2\cos(2u)-1\), we have
\[
 \begin{aligned}
 V^2-3S^2&=\rho^{-2a}A(\phi), & A(u)&=2\cos(2au)-1,\\
 \re(Z^2)&=\rho^{-2a}\cos(2a\phi), &
 w&=\rho^{-b}\cos(b\phi)-1 .
 \end{aligned}
\]
The term in \(w^2\) involving \((\re H)^2\) and the term involving
\(|H|^2\) in \eqref{qrlim} both give the power \(\rho^{-(2a+2b)}\).
We want its average to grow, while the two smaller powers coming
from \(w^2\) have bounded averages.

The threshold is exponent one. Indeed, for \(0<\sigma<1\), the
mean value identity for \(Y^\sigma\) gives
\begin{equation}
  1=\re\av{Y^\sigma}
   =\av{\rho^{-\sigma}\cos(\sigma\phi)}
   \ge\cos(\sigma\pi/2)\av{\rho^{-\sigma}} .
  \label{subcrit}
\end{equation}
At exponent one the last bound disappears. In fact,
\(\rho\le 1-r+|t|\) for \(-\pi\le t\le\pi\), so
\begin{equation}
 \av{\rho^{-1}}\ge\frac1\pi\int_0^\pi\frac{dt}{1-r+t}
  =\frac1\pi\log\!\left(1+\frac{\pi}{1-r}\right)
   \longrightarrow+\infty .
 \label{loggrowth}
\end{equation}
We therefore impose
\begin{equation}
      2a+2b=1,\qquad b=\tfrac12-a,\qquad d=2a+b=1-b .
      \label{critical4}
\end{equation}
As \(0<a<1/4\), this gives \(1/4<b<1/2\). The other two exponents
are \(2a+b=1-b\) and \(2a=1-2b\), both strictly between zero and one.

\subsection{Why only the angle at the endpoint matters}\label{endangle}
\running{The endpoint angle}
With \(\lambda=3b/(2d)\) as in \eqref{qrlim}, put
\[
 \Phi(u)=A(u)\cos^2(bu)-\lambda\cos(2au),\qquad C_4(a)=\Phi(\pi/2).
\]
Expanding the square of \(w=\rho^{-b}\cos(b\phi)-1\) gives, in full,
\begin{equation}
 \begin{split}
 Q_r^{(4)}={}&\av{\rho^{-1}\Phi(\phi)}
       -2\av{\rho^{-(1-b)}A(\phi)\cos(b\phi)}\\
    &+\av{\rho^{-(1-2b)}A(\phi)}+\lambda .
 \end{split}
 \label{radial4}
\end{equation}
All terms after the first are bounded independently of \(r\) by
\eqref{subcrit}. In the first we would like to replace \(\Phi(\phi)\)
by \(C_4(a)\). Why should this be possible? At \(t=0\), for instance,
\(\rho^{-1}\) takes its largest value and \(\phi\) is zero.

\begin{center}
\begin{tikzpicture}[x=1cm,y=1cm,>=Stealth,font=\small]
 \coordinate (O) at (0,0);
 \coordinate (C) at (2.6,0);
 \coordinate (P) at (1.092,1.11593);
 \draw[muted,->] (-.45,0)--(5.05,0);
 \draw[muted,->] (0,-2.05)--(0,2.13);
 \draw[ocean,thick] (C) circle (1.876cm);
 \draw[muted,dashed] (C)--(P) node[midway,above right] {\(r\)};
 \draw[rust,thick] (O)--(P) node[midway,above left=-.4pt] {\(\rho\)};
 \draw[ocean,thin] (.58,0) arc(0:45.62:.58);
 \node[ocean] at (15:1.23) {\(\lvert\phi\rvert\)};
 \fill[rust] (P) circle (1.8pt);
 \draw[rust,thin] (P)--(.72,1.76);
 \node[above,rust] at (.82,1.73) {\(1-re^{it}\)};
 \fill[muted] (C) circle (1.6pt) node[below=2pt] {\(1\)};
 \node[below left] at (O) {\(0\)};
 \node[anchor=west,text width=6.9cm,align=left] at (5.55,0) {%
   The point \(1-re^{it}\) runs around the circle of radius \(r\)
   centered at \(1\). Its argument is \(-\phi\).
   The real part of its reciprocal is
   \(\rho^{-1}\cos\phi\), whose average is exactly \(1\)
   for every \(r<1\).};
\end{tikzpicture}
\end{center}

This last identity controls the error. Let
\(M=\max_{|u|\le\pi/2}|\Phi'(u)|\). Since \(\Phi\) is even, it has
the same value at both endpoints. The mean value theorem gives
\[
  |\Phi(\phi)-C_4(a)|
       \le M(\pi/2-|\phi|)\le(\pi/2)M\cos\phi ,
\]
where the second inequality uses \(\sin u\ge 2u/\pi\) on
\([0,\pi/2]\). Multiplying by \(\rho^{-1}\) and averaging bounds
the error by \((\pi/2)M\re\av{Y}=(\pi/2)M\). Consequently
\begin{equation}
            Q_r^{(4)}=C_4(a)\av{\rho^{-1}}+O_a(1).
            \label{angular4}
\end{equation}
By \eqref{loggrowth}, a single choice of \(a\) with \(C_4(a)>0\)
will suffice.

\subsection{The sign at the fourth power}\label{signfour}
\running{The contradiction at the fourth power}
We now use the freedom left in \(a\). Substituting \(b=1/2-a\)
gives
\[
 \cos^2(\pi b/2)=\frac{1+\sin(\pi a)}{2}, \qquad
 \lambda=\frac{3(1-2a)}{2(1+2a)} .
\]
Thus the number we need is
\begin{equation}
 C_4(a)=
 \underbrace{(2\cos(\pi a)-1)\frac{1+\sin(\pi a)}{2}}_{U(a)}
 -\underbrace{\frac{3(1-2a)}{2(1+2a)}\cos(\pi a)}_{W(a)} .
 \label{endpoint4}
\end{equation}
At \(a_0=1/4\), we have \(b=1/4\), \(\lambda=1/2\) and
\[
       U(a_0)=W(a_0)=\frac{\sqrt2}{4}.
\]
The two terms cancel at the endpoint. We use \(a_0\) only in this
scalar formula. The functions in the proof will use \(a<a_0\).

\lead{Moving to the left}
Differentiating the first product and using \(\lambda'(a)=-6/(1+2a)^2\)
for the second one yields
\[
 \begin{aligned}
 U'(a_0)&=-\pi\frac{\sqrt2}{2}\Big(1+\frac{\sqrt2}{2}\Big)
      +\frac{\pi}{2}(\sqrt2-1)\frac{\sqrt2}{2}
        =-\frac{3\pi\sqrt2}{4},\\
 W'(a_0)&=-\frac83\frac{\sqrt2}{2}
             -\frac{\pi}{2}\frac{\sqrt2}{2}
        =-\frac{4\sqrt2}{3}-\frac{\pi\sqrt2}{4}.
 \end{aligned}
\]
Subtracting gives
\[
              C_4'(1/4)=\frac{\sqrt2}{6}(8-3\pi)<0 .
\]
Since \(C_4(1/4)=0\), we have \(C_4(a)>0\) for \(a\) sufficiently
close to \(1/4\) from the left.

\begin{proof}[Proof of Theorem~\ref{fourth}]
Suppose \(N_{4,n}\le 1+\sqrt2\), so Proposition~\ref{upper-necessary}
applies. Fix \(a<1/4\) as above, and hence \(b=1/2-a\).
By \eqref{angular4} and \eqref{loggrowth} we can choose \(r<1\)
with \(Q_r^{(4)}>0\). With this \(r\) fixed, \eqref{qrlim} gives
a finite integer \(N\) with \(Q_{N,r}^{(4)}>0\).

Finally take a sufficiently small nonzero \(\eps\) in \eqref{potential}.
By \eqref{pairfour} the cone condition still holds, while
\eqref{expand4} gives \(\mathcal J(f_\eps)>1\), contradicting
\eqref{Splus}. The allowed size of \(\eps\) can depend on both
\(r\) and \(N\). No uniform Taylor estimate in these parameters
is required.
\end{proof}

\section{The remaining exponents above two}\label{largerp}
\running{The other exponents above two}
\begin{theorem}\label{allupper}
If \(n\ge2\) and \(2<p<\infty\), then
\[
                        N_{p,n}>\cot\frac{\pi}{2p}.
\]
\end{theorem}
We keep the same functions and the same order of choices as for the
fourth power. Two calculations need attention. We must take the
second variation of a general power, and we must check the sign
of the derivative that gave us \(8-3\pi\) for \(p=4\).

\subsection{Taking a general power}\label{generalpower}
Assume \eqref{H} with \(h=\pi/(2p)\) and \(K=\cot h\). By
Proposition~\ref{upper-necessary} we have \eqref{Splus}.
In \eqref{YZ} choose \(0<a<1/p\). Then \(|\arg Z|<a\pi/2<h\),
so \(V>K|S|\). The function \(Z^p\) is analytic past the closed
disc and \(Z(0)^p=1\). Thus \eqref{eqcase} becomes
\[
             \mathcal J_p(f_0)=\re\av{Z^p}=1.
\]
Use \(u,g,f_\eps\) from \eqref{potential} and \(w=\re(Y^b)-1\)
as in \eqref{choosew}. Neither \eqref{pairfour} nor the calculation
of the length in \eqref{powerinput} used the value of \(p\).

For fixed \(r,N,a,b\) and small \(|\eps|\), the cone condition
persists and all complex numbers in \eqref{powerinput} stay in
a compact subset of the open right half-plane. We can therefore
expand the principal power uniformly. The coefficient of \(\eps^2\)
before taking real parts and averaging is
\[
   pZ^{p-1}\frac{w^2}{2V}\sin^2 y
    -\frac{p(p-1)}{2} Z^{p-2}(T_Nw)^2\cos^2 y .
\]
As before, the linear term averages to zero in \(y\). Averaging the
two squares supplies a factor \(1/2\) in each term. We obtain
\begin{align}
 \mathcal J_p(f_\eps)
     &=1+\frac p4\,\eps^2 Q_{N,r}^{(p)}+o(\eps^2),\label{expandp}\\
 Q_{N,r}^{(p)}
     &=\left\langle \frac{\re(Z^{p-1})}{V} w^2\right\rangle
          -(p-1)\re\av{Z^{p-2}(T_Nw)^2}. \label{qgeneral}
\end{align}
At \(p=4\), the first weight is \(\re(Z^3)/V=V^2-3S^2\)
and \(p/4=1\), just as in \eqref{expand4}--\eqref{qfour}.
Again \eqref{Splus} requires \(Q_{N,r}^{(p)}\le0\) for every \(N\).

\subsection{The two exponents and the endpoint value}\label{generalendpoint}
\running{The endpoint value for general powers}
In the last term of \eqref{qgeneral} we have
\(Z^{p-2}=Y^\mu\), where \(\mu=(p-2)a\). Thus
Lemma~\ref{frequency-lemma} applies with \(d=\mu+b\). Setting
\(\lambda=(p-1)b/(2d)\) gives
\begin{equation}
 \begin{split}
 Q_r^{(p)}&:=\lim_{N\to\infty}Q_{N,r}^{(p)}\\
 &=\left\langle\frac{\re(Z^{p-1})}{V}w^2\right\rangle
    -\lambda\left(\av{\re(Z^{p-2})|H|^2}-1\right).
 \end{split}
 \label{qgenerallim}
\end{equation}
To see which powers of \(\rho^{-1}\) occur, write
\(Z=\rho^{-a}e^{ia\phi}\) as before. Then
\[
  \frac{\re(Z^{p-1})}{V}=\rho^{-\mu}A(\phi),\qquad
  A(u)=\frac{\cos((p-1)au)}{\cos(au)},\qquad
  \re(Z^{p-2})=\rho^{-\mu}\cos(\mu\phi).
\]
For \(p=4\), the identity \(\cos(3u)/\cos u=2\cos(2u)-1\)
recovers the earlier \(A\). In general, since
\(0<a<(p-1)a<1\), the new \(A\) is smooth and positive on
\([-\pi/2,\pi/2]\).

\lead{The analogue of \eqref{critical4}}
The two largest powers now have exponent \(\mu+2b\). We take
\[
   b=\frac{1-(p-2)a}{2},\qquad
   \frac1p<b<\frac12,\qquad d=\mu+b=1-b .
\]
In particular \(\mu+2b=1\). Set
\[
       \Phi(u)=A(u)\cos^2(bu)-\lambda\cos(\mu u).
\]
Expanding \(w^2\) in \eqref{qgenerallim} gives the analogue of
\eqref{radial4},
\[
 \begin{aligned}
 Q_r^{(p)}={}&\av{\rho^{-1}\Phi(\phi)}
       -2\av{\rho^{-(1-b)}A(\phi)\cos(b\phi)}\\
    &+\av{\rho^{-(1-2b)}A(\phi)}+\lambda .
 \end{aligned}
\]
The remaining powers still have exponents \(1-b\) and \(1-2b\).
They satisfy \eqref{subcrit}, and \(\Phi\) is again even with bounded
derivative. Thus the estimate in \sect{endangle} gives
\begin{equation}
    Q_r^{(p)}= C_p(a)\av{\rho^{-1}}+O_{p,a}(1),\qquad
    C_p(a)=\Phi(\pi/2).
    \label{angularp}
\end{equation}
All dependence of the sign of the leading term on \(p\) is now
contained in the value of \(\Phi\) at one angle.

\subsection{Differentiating at the endpoint}\label{generalderivative}
\running{The derivative at the endpoint}
Keep \(p>2\) fixed. We must remember that \(b\) varies with \(a\).
In the notation of \sect{generalendpoint},
\begin{equation}
 C_p(a)=
 \underbrace{\frac{\cos((p-1)\pi a/2)}{\cos(\pi a/2)}
                  \cos^2(\pi b/2)}_{U(a)}
 -\underbrace{\frac{(p-1)b}{2(1-b)}
                   \cos((p-2)\pi a/2)}_{W(a)} .
 \label{Cp}
\end{equation}
Let \(a_0=1/p\). Then \(b(a_0)=1/p\) and \(h=\pi/(2p)\).
Using \((p-1)h=\pi/2-h\) and \((p-2)h=\pi/2-2h\), we find
\[
    U(a_0)=\tan h\,\cos^2 h=\sin h\cos h,\qquad
    W(a_0)=\tfrac12\sin(2h)=\sin h\cos h .
\]
Thus \(C_p(a_0)=0\), as in the quartic case.

\lead{The first product}
At \(a=a_0\) the derivative of the cosine ratio in \(U\) is
\[
 \frac{\pi}{2}\left(
   -(p-1)\frac{\sin((p-1)h)}{\cos h}
   +\frac{\cos((p-1)h)\sin h}{\cos^2 h}
 \right)=\frac{\pi}{2}\big(-(p-1)+\tan^2 h\big).
\]
The other factor has derivative \(-(\pi/2)b'\sin(2h)\) there,
where \(b'=-(p-2)/2\). Setting \(x=2h=\pi/p\), we obtain
\[
 \begin{aligned}
 U'(a_0)
 &=\frac{\pi}{2}\big(-(p-1)\cos^2 h+\sin^2 h\big)
        +\frac{\pi}{4}(p-2)\tan h\sin(2h)\\
 &=-\frac{\pi}{2}(p-1)\cos x .
 \end{aligned}
\]

\lead{The second product}
The prefactor in \(W\) has value \(1/2\) at \(a_0\) and derivative
\[
 \left.\frac{(p-1)b'}{2(1-b)^2}\right|_{a=a_0}
       =-\frac{p^2(p-2)}{4(p-1)} .
\]
Consequently,
\[
   W'(a_0)=-\frac{p^2(p-2)}{4(p-1)}\sin x
                -\frac{\pi}{4}(p-2)\cos x .
\]
Subtracting these two derivatives and using \(px=\pi\) gives
\begin{equation}
 C_p'(a_0)=\frac{p^2}{4}
       \left(\frac{p-2}{p-1}\sin x-x\cos x\right).
 \label{Cpprime}
\end{equation}
As a check, with \(p=4\) and \(x=\pi/4\) the right side is
\(4(\sqrt2/2)(2/3-\pi/4)=\sqrt2(8-3\pi)/6\), the derivative
found in \sect{signfour}.

\subsection{The sign for every \texorpdfstring{\(p>2\)}{p above two}}\label{generalsign}
\running{The sign and the conclusion}
As \(p\) ranges over \((2,\infty)\), the angle \(x=\pi/p\) ranges
over \((0,\pi/2)\). We need the expression in parentheses in
\eqref{Cpprime} to be negative. Substituting \(p=\pi/x\) gives
\[
 \frac{p-2}{p-1}=\frac{\pi-2x}{\pi-x}.
\]
Multiplication by \(-(\pi-x)\) therefore reduces our assertion to
\[
 L(x):=x(\pi-x)\cos x-(\pi-2x)\sin x>0,
                     \qquad 0<x<\pi/2 .
\]
Both endpoints give zero. On differentiation the two terms
containing \((\pi-2x)\cos x\) cancel, leaving
\[
                 L'(x)=\big(2-x(\pi-x)\big)\sin x .
\]
On this interval \(x(\pi-x)\) increases strictly from \(0\) to
\(\pi^2/4>2\). Thus \(L\) first increases strictly and then
decreases strictly back to zero. This proves \(L(x)>0\) throughout
the open interval. We conclude that
\[
      C_p(1/p)=0,\qquad C_p'(1/p)<0 .
\]
In particular \(C_p(a)>0\) for \(a<1/p\) sufficiently close to \(1/p\).

\begin{center}
\begin{tikzpicture}[x=6cm,y=8cm,>=Stealth,font=\small]
 \draw[muted,->] (-.055,0)--(1.715,0) node[right] {\(x\)};
 \draw[muted,->] (0,-.015)--(0,.27) node[above] {\(L(x)\)};
 \draw[pale,dashed,thick] (.887129,0)--(.887129,.203239);
 \draw[ocean,very thick,domain=0:1.570796,samples=95,smooth,variable=\t]
      plot (\t,{\t*(pi-\t)*cos(deg(\t))-(pi-2*\t)*sin(deg(\t))});
 \fill[rust] (.887129,.203239) circle (1.85pt) node[above=2pt] {\(x_0(\pi-x_0)=2\)};
 \node[rust,below] at (.887129,0) {\(x_0\)};
 \node[muted,below left] at (0,0) {\(0\)};
 \node[muted,below] at (1.570796,0) {\(\pi/2\)};
 \node[ocean] at (.39,.165) {\(L'>0\)};
 \node[ocean] at (1.36,.15) {\(L'<0\)};
\end{tikzpicture}
\end{center}

\begin{proof}[Proof of Theorem~\ref{allupper}]
Under the assumption \(N_{p,n}\le\cot(\pi/(2p))\), we have derived
\eqref{Splus} and the resulting restriction \(Q_{N,r}^{(p)}\le0\).
Choose \(a\) as above and put \(b=(1-(p-2)a)/2\). By
\eqref{angularp} and \eqref{loggrowth}, \(Q_r^{(p)}\to+\infty\)
as \(r\to1\). Fix \(r<1\) for which \(Q_r^{(p)}>0\). At this
fixed \(r\), \eqref{qgenerallim} gives \(Q_{N,r}^{(p)}>0\)
for some finite \(N\).

With all these choices made, the smooth real mean-zero function
\(f_\eps\) in \eqref{potential} satisfies \(|e_1+Rf_\eps|>K|f_\eps|\)
for all sufficiently small \(|\eps|\). For such \(\eps\ne0\),
\eqref{expandp} gives \(\mathcal J_p(f_\eps)>1\), a contradiction.
\end{proof}

Together with Corollary~\ref{smallp}, this proves the strict
inequality for every \(n\ge2\) and \(1<p<\infty\), \(p\ne2\).
In dimension one the vector has just one component, and for \(p=2\)
Plancherel gives \(N_{2,n}=1\) in every dimension.

\section*{A remark on individual Riesz transforms}

The localization argument of \S5 also gives a short
passage between two recent results of Ba{\~n}uelos,
Hormozi and Volberg \cite{BHV1,BHV2} on sharp weak-type
inequalities for individual Riesz transforms.

The resemblance between \cite[(5.2)]{BHV2} and~(L)
is striking, although the two inequalities arise in
conceptually different ways. In \cite{BHV1,BHV2} the
one-dimensional Bellman function enters the variational
problem at the outset. In our treatment of the vector
Riesz transform, the extremal problem itself defines
the Bellman function, and high-frequency oscillations
yield its Bellman dynamics before we know its explicit
form.

For $1\leq p\leq 2$, let $u_p$ be the harmonic extension
of $|s|^p$ to the strip
\[
  \Pi=\{(s,t)\in\mathbb R^2:|t|<1\},
\]
with polynomial growth, and put $u_p(s,t)=|s|^p$
for $|t|\geq 1$. Write
\[
  a_p=u_p(0,0),\qquad U_p=a_p-u_p.
\]
We work on the normalized torus $\mathbb T^n$ and
fix a single Riesz transform $R_j$.

Theorem~2.2 of \cite{BHV1} gives
\[
  \left\langle U_1(f,R_jf)\right\rangle\leq 0.
\]
We first observe that localization allows us to retain
the mean of $f$ and, more generally, to introduce two
independent translations.

Indeed, put
\[
  \mathcal E(s,t)=
  \sup_h\left\langle U_1(s+h,t+R_jh)\right\rangle,
\]
where the supremum is taken over all real mean-zero
trigonometric polynomials on $\mathbb T^n$.
Since $u_1(s,t)\geq |s|$, choosing $h=0$ and using
Jensen's inequality give
\[
  U_1(s,t)\leq\mathcal E(s,t)\leq a_1-|s|.
\]
Moreover, the result of \cite{BHV1} gives
\[
  \mathcal E(0,0)=U_1(0,0)=0.
\]

The proof of Lemma~4 applies with $U_1$ in place of
$P$ and $R_j$ in place of $R$. Testing the resulting
inequality with $r\cos x_j$ gives
\[
  \mathcal E(s,t)\geq
  \left\langle
  \mathcal E(s+r\cos x_j,t-r\sin x_j)
  \right\rangle_{x_j}.
\]
Thus $\mathcal E$ is superharmonic. Since $U_1$ is
harmonic in $\Pi$, the difference
\[
  \mathcal E-U_1
\]
is nonnegative and superharmonic in $\Pi$ and vanishes
at the origin. The minimum principle therefore gives
$\mathcal E=U_1$ throughout the strip. Outside the strip
the same equality follows from the two bounds above.

Taking $s=\langle f\rangle$ and
$h=f-\langle f\rangle$, we have thus proved
\begin{equation}\label{stripmean}
  \left\langle u_1(f,t+R_jf)\right\rangle
  \geq u_1(\langle f\rangle,t).
\end{equation}
This extends to real $f\in L^1$ by approximation,
using the weak-type $(1,1)$ estimate and Fatou's
lemma applied to the nonnegative function
$U_1(s,t)+|s|$.

We may now pass to $1<p\leq 2$. Indeed, by
\cite[(4.9)]{BHV2},
\[
  u_p(s,t)=\frac{p(p-1)}2\int_0^\infty
  \big[u_1(s+r,t)+u_1(s-r,t)-2r\big]
  r^{p-2}\,dr.
\]
The integrand is nonnegative since $u_1(s,t)\geq |s|$.
Applying \eqref{stripmean} to $f+r$ and $f-r$,
adding the two inequalities, subtracting $2r$
and integrating, Tonelli's theorem gives
\[
  \left\langle u_p(f,t+R_jf)\right\rangle
  \geq u_p(\langle f\rangle,t).
\]
Taking $t=0$ and rescaling recovers
\cite[(5.2)]{BHV2}, and hence the sharp weak-type
$(p,p)$ estimate for $R_j$ on the torus.

\lead{AI disclosure}\label{largerp}
\running{The use of AI} We used ChatGPT's Astra 6.3 model for this project. The negative answer arose from an attempt to show that the estimate was true, through the use of the connections between the Riesz transforms and the Hilbert transform.

\running{References}
\phantomsection
\pdfbookmark[1]{References}{references}
\end{document}